\documentclass[11pt,a4paper]{amsart}
\usepackage[T1]{fontenc}
\usepackage{lmodern}
\usepackage[margin=27mm,top=24mm,bottom=25mm]{geometry}
\usepackage{amsmath,amssymb,amsthm}
\usepackage{microtype}
\usepackage{indentfirst}
\usepackage{etoolbox}
\usepackage[hidelinks,bookmarksnumbered]{hyperref}
\newtheorem{theorem}{Theorem}
\newtheorem{proposition}[theorem]{Proposition}
\newtheorem{lemma}[theorem]{Lemma}
\newtheorem{claim}{Claim}
\newtheorem{conjecture}[theorem]{Conjecture}
\AtBeginEnvironment{proof}{\setcounter{claim}{0}}
\newcommand{\Ch}{\mathrm{Ch}}
\newcommand{\dd}{\mathrm{d}}
\newcommand{\Div}{\mathrm{div}}
\newcommand{\e}{\mathrm{e}}
\renewcommand{\i}{\mathrm{i}}
\newcommand{\p}[1]{\partial_{#1}}
\newcommand{\pb}[1]{\partial_{\overline{#1}}}

\hypersetup{pdftitle={A counterexample to the Chern--Yamabe conjecture in positive Gauduchon degree}}
\title[A counterexample to the Chern--Yamabe conjecture]{A counterexample to the Chern--Yamabe conjecture\\[2pt]
	in positive Gauduchon degree}
\author{Jiaxuan Chen and Jiatong Wang}
\date{}
\begin{document}
	\begin{abstract}
		We construct a conformal class of Hermitian metrics of positive Gauduchon degree on a Hopf surface and prove that it contains no metric of constant Chern scalar curvature. This answers the Chern--Yamabe conjecture in the negative.
	\end{abstract}
	\maketitle
	
	\section{Introduction}
	
	The classical Yamabe problem asks whether a Riemannian metric of constant scalar curvature exists in every conformal class on a smooth manifold. Motivated by this problem, Angella, Calamai, and Spotti \cite{angella2017chern} proposed the Chern--Yamabe conjecture: 
	\begin{conjecture}[Chern--Yamabe]
		Let \(X\) be a compact complex manifold. Then every conformal class of Hermitian metrics on \(X\) contains a metric of constant Chern scalar curvature.
	\end{conjecture} 
	In the same paper, they verified it when the Gauduchon degree is nonpositive. More precisely, let \(X\) be a compact complex manifold and \([g]\) be a conformal class of Hermitian metrics such that \(\Gamma_X([g])\leq 0\). Then there exists a metric \(\tilde{g}\in[g]\) of constant Chern scalar curvature.
	
	In this paper, we give a counterexample to the Chern--Yamabe conjecture in a conformal class of Hermitian metrics of positive Gauduchon degree. 
	
	For a \((1,0)\)-form \(\omega\) on a complex manifold, define \(|\omega|^2\) to be the symmetric bilinear form \((v,w)\mapsto \frac{\i}{2}\omega\wedge\overline\omega(v,Jw)\) on the real tangent bundle, which is positive semidefinite and \(J\)-invariant. 
	
	\begin{theorem}
		\label{MT} 
		Fix \(0<q<1\). Let 
		\[X_q=(\mathbb{C}^2\setminus\{0\})/\langle T\rangle \] be the Hopf surface, where \(T(z_0,z_1)=(q\e^{\i\alpha}z_0, q^3\e^{\i\beta}z_1) \), \(\alpha=2\sqrt{2}\pi\), \(\beta=2\sqrt{3}\pi\). Set \(D(z_0,z_1)=|z_0|^6+|z_1|^2\) on \(\mathbb{C}^2\setminus\{0\}\). Set \[g=D^{-4/3}|z_0\dd z_1-3z_1\dd z_0|^2+\frac{1}{9}|\partial \log D|^2.\]
		The bilinear form \(g\) is a Riemannian metric and descends to a Gauduchon metric \(g\) on \(X_q\). The Gauduchon degree \(\Gamma_{X_q}([g])\) is positive, and for every smooth function \(f\in C^{\infty}(X_q,\mathbb{R})\), the Chern scalar curvature \(S^{\Ch}(\e^fg)\) is not constant.
	\end{theorem}
	
	There are three key constants in the counterexample \(X_q\): \(\alpha\), \(\beta\), and the exponent \(3\) of \(q\). The main idea is to reduce the conformal equation to an ordinary differential equation and derive a contradiction by constructing an increasing energy with the same limit at \(\pm\infty\), where the exponent \(3\) plays a crucial role.
	
	Testing the conformal equation against \(Zf\), where \(Z\) generates the weighted dilation flow, shows that every solution is invariant under this flow. The deck transformation then induces a dense rotation on each angular two-torus, reducing the equation to an ODE.
	
	It would be interesting to find a geometric criterion for nonexistence in a given Hermitian conformal class.
	
	\subsection*{Use of artificial intelligence} 
	The counterexample was discovered by generative AI tools. The authors independently and rigorously verified every step of the construction and the proof, streamlined the presentation, and take full responsibility for the content of the paper.
	
	\subsection*{Acknowledgements}
	The authors thank Professor Yalong Shi for suggesting this problem in his class and his valuable encouragement.
	\section{Preliminaries and Notation}
	
	Let \(X\) be a compact connected complex manifold of dimension \(n\). Let \(g\) be a \(J\)-invariant Riemannian metric on \(X\) and \(g_\mathbb{C}\) be its \(\mathbb{C}\)-bilinear extension to the complexified tangent bundle \(TX\otimes\mathbb{C}\). Then \((v,w)\mapsto 2g_\mathbb{C}(v,\overline{w})\) is a Hermitian metric on \(T^{1,0}X\), denoted by \(h\). Conversely, from the Hermitian metric on \(T^{1,0}X\), we can reconstruct the Riemannian metric on the real tangent space: \(g(v,w)=\mathrm{Re} h(v^{1,0},w^{1,0})\), where \(v^{1,0}=\frac12(v-\i Jv)\).
	
	Let \(\{z^i\}\) be local holomorphic coordinates on \(X\), and write \(\partial_i = \frac{\partial}{\partial z^i}\) and \(\partial_{\bar{i}} = \frac{\partial}{\partial \bar{z}^i}\). Throughout this paper, we adopt the Einstein summation convention over repeated indices. Let \(g_{i\bar{j}}=h\left(\p{i},\p{j}\right)\), and let \(C=(g_{i\bar{j}})\) be the Gram matrix. If we view \(X\) as a Riemannian manifold with coordinates \((x^1=\mathrm{Re}z^1,\cdots,x^n=\mathrm{Re}z^n,y^1=\mathrm{Im}z^1,\cdots, y^n=\mathrm{Im}z^n)\), then the Gram matrix of the Riemannian metric is given by \(\begin{pmatrix}
		\operatorname{Re}C&\operatorname{Im}C\\-\operatorname{Im}C&\operatorname{Re}C
	\end{pmatrix}\).
	Let \(g^{\bar{j}i}\) be the \((j,i)\)-th entry of \(C^{-1}\). Define the K\"{a}hler form of \(g\) to be \(\omega_g=\frac{\i}{2}g_{i\bar{j}}\dd z^{i}\wedge \dd \overline{z}^j\). The volume form on \(X\) is \(\dd V_g=\omega_g^n/n!\).
	
	The Chern scalar curvature is defined by
	\begin{equation}
		S^{\Ch}(g)=-2g^{\bar{l}k}\p{k}\pb{l}\log\det C. \label{csc}
	\end{equation}
	For a smooth function \(f\), define its Chern Laplacian \(\Delta^{\Ch}_gf\) to be \(-4g^{\bar{l}k}\p{k}\pb{l}f\). 
	Then we have
	\begin{equation*}
		S^{\Ch}(g)=\frac12\Delta^{\Ch}_g\log\det C.
	\end{equation*}
	
	Define the Lee form of \(g\) to be the unique real \(1\)-form \(\theta\) satisfying \(\dd\omega_g^{n-1}=\theta\wedge\omega_g^{n-1}\). 
	
	For a Riemannian manifold \((X,g)\) and \(f\in C^\infty(X,\mathbb{R})\), we define the Laplacian of \(f\) to be \(\Delta_g f=-\Div_g(\nabla_g f)\).
	
	Gauduchon \cite{gauduchon19841} proved the relation between \(\Delta^{\Ch}_g\) and \(\Delta_g\): for \(f\in C^\infty(X,\mathbb{R})\), 
	\begin{equation}
		\Delta^{\Ch}_gf=\Delta_gf+\langle \theta, \dd f\rangle_g,\label{dde}
	\end{equation}
	where \(\theta\) is the Lee form.
	
	Let \(g\) be a Hermitian metric on a complex manifold \(X\) of dimension \(n\). We define the conformal class of \(g\) as \[[g]:=\{\e^{f}g\mid f\in C^{\infty}(X,\mathbb{R})\}.\]
	
	A Hermitian metric \(g\) on \(X\) is said to be Gauduchon if \(\partial\overline{\partial}\omega_g^{n-1}=0\). Gauduchon \cite{gauduchon1977theoreme} proved that for any compact complex manifold of dimension \(n\geq 2\), there exists a unique Gauduchon metric \(\tilde{g}\) in each conformal class such that \(\int_X \dd V_{\tilde{g}}=1\). Such a metric is called the Gauduchon representative of the conformal class. The Gauduchon degree of a conformal class \([g]\) is defined as \[\Gamma_X([g]):=\int_XS^{\Ch}(\tilde{g})\dd V_{\tilde{g}},\]
	where \(\tilde{g}\) is the Gauduchon representative of \([g]\).
	
\section{The Gauduchon Metric on the Hopf Surface}
	
	Let \(W=\mathbb{C}^2\setminus\{0\}\), and let \(X_q=W/\langle T\rangle\) be the Hopf surface defined in Theorem~\ref{MT}. By Kodaira \cite{kodaira1966complex}, \(X_q\) is a compact complex surface. Let \(D(z_0,z_1)=|z_0|^6+|z_1|^2\) and let \(g=D^{-4/3}|z_0\dd z_1-3z_1\dd z_0|^2+\frac{1}{9}|\partial \log D|^2\) be the metric in Theorem~\ref{MT}. Set \(A=z_0\dd z_1-3z_1\dd z_0\), \(B=\partial D/3=|z_0|^4\overline{z}_0\dd z_0+\frac13\overline{z}_1\dd z_1\); then \(g=D^{-4/3}|A|^2+D^{-2}|B|^2\). To show that \(g\) is a Riemannian metric on \(W\), it is enough to show that the equations \(Ax=Bx=0\) have only the trivial solution in the real tangent space at each point.
	Let \(x=\eta_0\p{z_0}+\overline{\eta}_0\partial_{\overline{z}_0}+\eta_1\p{z_1}+\overline{\eta}_1\partial_{\overline{z}_1}\) be a real tangent vector. Then \[Ax=Bx=0\iff -3z_1\eta_0+z_0\eta_1=|z_0|^4\overline{z}_0\eta_0+\frac13\overline{z}_1\eta_1=0.\]
	
	Because the determinant 
	\[\begin{vmatrix}
		-3z_1&z_0\\|z_0|^4\overline{z}_0&\frac13\overline{z}_1
	\end{vmatrix}=-D\]
	is nonzero, the equations \(Ax=Bx=0\) have only the trivial solution. Therefore \(g\) is nondegenerate. Because \(g\) is positive semidefinite, it is a Riemannian metric.
	
	Consider the one-parameter group of dilations on \(W\): \(\Phi_\tau(z_0,z_1)=(\e^\tau z_0,\e^{3\tau}z_1)\), where \(\tau \in\mathbb{R}\). The maps \(\Phi_\tau\) and \(T\) commute for every \(\tau\). We next show that both \(T\) and \(\Phi_\tau\) are isometries of \((W,g)\). It follows that \(g\) descends to a metric on \(X_q\), which we again denote by \(g\). The flow \(\{\Phi_\tau\}\) then descends to an isometric flow on \(X_q\).
	
	Pulling back \(D\), \(A\), and \(B\), we obtain
	\[\begin{aligned}
		(T^*D)(z_0,z_1)&=\left|q\e^{\i\alpha}z_0\right|^6+\left|q^3\e^{\i\beta}z_1\right|^2=q^6D(z_0,z_1),\\
		(T^*A)(z_0,z_1)&=q\e^{\i\alpha}z_0\dd\left(q^3\e^{\i\beta}z_1\right)-3q^3\e^{\i\beta}z_1\dd\left(q\e^{\i\alpha}z_0\right)=q^4\e^{\i(\alpha+\beta)}A(z_0,z_1),\\
		(T^*B)(z_0,z_1)&=\left|q\e^{\i\alpha}z_0\right|^4\overline{q\e^{\i\alpha}z_0}\dd\left(q\e^{\i\alpha}z_0\right)+\frac13\overline{q^3\e^{\i\beta}z_1}\dd\left(q^3\e^{\i\beta}z_1\right)=q^6B(z_0,z_1).
	\end{aligned}\]
	Hence \(T^*g=g\). By a similar calculation, we obtain \((\Phi_\tau)^* g=g\) for every \(\tau\in\mathbb{R}\).
	
	Let \(Z\) denote the infinitesimal generator of \(\{\Phi_\tau\}\); \(Z\) is a Killing field.
	
	\begin{lemma}
		\label{lm1}
		Define \[a=\frac{2|z_0|^4}{3D^{2/3}}.\]
		Then \(a\) descends to \(X_q\), and on \(X_q\), the following identities hold:
		\begin{equation}
			\Delta^{\Ch}_g=\Delta_g-aZ,\quad S^{\Ch}(g)=4a,\quad Za\equiv 0.\label{la}
		\end{equation}
		
	\end{lemma}
	
	\begin{proof}
		Let \(U=\{(z_0,z_1)\in W\mid z_0z_1\neq 0\}\) be an open dense subset of \(W\). In a sufficiently small open set contained in \(U\), introduce local coordinates \(\zeta=t+\i\psi=\log z_1-3\log z_0\), \(\xi=r+\i\varphi=\log z_0\). Set \(y(t)=\e^{2t}\), \(s(t)=\log y-\frac{4}{3}\log(1+y)\), \(b(t)=y/(3(1+y))\). Then in these coordinates, we have \[\begin{aligned}
			D&=\lvert z_0\rvert ^6+\lvert z_1\rvert^2=\e^{6r}+\e^{2(t+3r)}=\e^{6r}(1+y),\\
			A&=z_0z_1\left(\frac{\dd z_1}{z_1}-\frac{3\dd z_0}{z_0}\right)=z_0z_1\dd \zeta,\\
			\partial \log D&=\frac{3\lvert z_0\rvert^6\frac{\dd z_0}{z_0}+\lvert z_1\rvert^2\frac{\dd z_1}{z_1}}{\lvert z_0\rvert ^6+\lvert z_1\rvert^2}=3(\dd \xi +b\dd \zeta),\\
			g&=D^{-4/3}\lvert A\rvert^2+\frac{1}{9}\lvert\partial\log D\rvert^2=\e^s\lvert\dd \zeta\rvert^2+\lvert\dd \xi+b\dd \zeta\rvert^2.
		\end{aligned}\]
		In the coordinates \((\zeta,\xi)\), the Gram matrix is \(C=\begin{pmatrix}
			\e^s+b^2&b\\b&1
		\end{pmatrix}\), and \(\det C=\e^s\). The inverse matrix of \(C\) is \(C^{-1}=\e^{-s}\begin{pmatrix}
			1&-b\\-b&\e^s+b^2
		\end{pmatrix}.\)
		
		Since \(\Phi_\tau(t,r,\psi,\varphi)=(t,r+\tau,\psi,\varphi)\), the Killing field is \(Z=\partial_r\).
		
		In the real coordinates \((t,r,\psi,\varphi)\), the Gram matrix of \(g\) on \(W\) is \(G=\mathrm{diag}(C,C)\) since \(C\) is a real matrix.
		
		We compute \(a\): \[a=\frac{2\e^{4r}}{3\e^{4r}(1+\e^{2t})^{2/3}}=\frac{2}{3(1+\e^{2t})^{2/3}}=\frac{(1+\e^{2t})^{4/3}}{\e^{2t}}\partial_t\left(\frac{\e^{2t}}{3(1+\e^{2t})}\right)=\e^{-s}\partial_t b.\]
		
		Since \(T\) acts by \(T(t,r,\psi,\varphi)=(t,r+\log q,\psi+\beta-3\alpha,\varphi+\alpha)\), leaving \(t\) unchanged, and \(a\) depends only on \(t\), we have \(T^*a=a\), so \(a\) descends to \(X_q\). 
		
		Because the covering map \(\pi:W\to X_q\) is a local isometry, it suffices to verify \eqref{la} on \(W\). Because \(U\) is a dense open subset of \(W\), it suffices to verify that \eqref{la} holds on \(U\). By \eqref{dde}, to prove \(\Delta^{\Ch}_g=\Delta_g-aZ\), it suffices to show that \(\langle\theta,\dd f\rangle_g=-aZf\) for every smooth function \(f\). Ganchev and Kassabov \cite[Eqs. (4.9) and (4.10)]{ganchev2006hermitian} showed that for a complex manifold of dimension \(2\) with coordinates \((z_0,z_1)\), \begin{equation}
			\label{thf}\langle\theta,\dd f\rangle_g=\frac{4}{\det C}\mathrm{Re}\Big((\partial_1g_{2\bar2}-\partial_2g_{1\bar2})\partial_{\bar{1}}f+(\partial_2g_{1\bar1}-\partial_1g_{2\bar1})\partial_{\bar{2}}f\Big).
		\end{equation}
		Here \(\partial_1g_{2\bar2}=0\) since \(g_{2\bar2}\equiv 1\) is constant, \(\partial_2g_{1\bar2}=\partial_\xi b\), \(\partial_2g_{1\bar1}=\partial_\xi(\e^s+b^2)\), \(\partial_1g_{2\bar1}=\partial_\zeta b\). Since \(s\) and \(b\) depend only on \(t\) by construction, \(\partial_\xi b=\partial_\xi(\e^s+b^2)=0\). The only nonzero term in \eqref{thf} is \[\begin{aligned}
			&-4\e^{-s}\mathrm{Re}(\partial_\zeta b\partial _{\bar\xi}f)\\
			=&-\e^{-s}\mathrm{Re}\Big(\partial _t b (\partial _rf+\i\partial _\varphi f)\Big)\\
			=&-\e^{-s}\partial _t b \partial _rf\\
			=&-aZf.
		\end{aligned}\]
		This proves that \(\Delta^{\Ch}_g=\Delta_g-aZ\).
		
		The Chern scalar curvature is \[S^\Ch(g)=\frac{1}{2}\Delta^{\Ch}_g\log\det C=\frac{1}{2}\Delta^{\Ch}_gs.\]
		Because \(s\) also depends only on \(t\), \[\begin{aligned}
			S^\Ch(g)&=-2\e^{-s}\partial_\zeta\partial_{\bar{\zeta}}\left(2t-\frac{4}{3}\log(1+\e^{2t})\right)\\
			&=-\frac12\e^{-s}\partial_t^2\left(2t-\frac{4}{3}\log(1+\e^{2t})\right)\\
			&=\frac{8}{3(1+\e^{2t})^{2/3}}\\
			&=4a.
		\end{aligned}\] 
		
		Because \(\partial_r\left(\frac{2}{3(1+\e^{2t})^{2/3}}\right)=0\), \(Za=0\).
		
	\end{proof}
	
	\begin{proposition}
		The metric \(g\) constructed above is Gauduchon, and \(\Gamma_{X_q}([g])>0\).
	\end{proposition}
	
	\begin{proof}
		From \(\langle\theta,\dd f\rangle_g=-aZf\) we obtain \(\theta^\sharp=-aZ\), or equivalently, \(\theta=-aZ^\flat\). Because \(Z\) is a Killing field, \(\dd^*Z^\flat=-\Div Z=0\). Thus \(\dd^*\theta=\langle\dd a,Z^\flat\rangle_g=Za=0\), which is equivalent to the statement that \(g\) is Gauduchon.
		
		Next we calculate the Gauduchon degree. Because \(g\) is Gauduchon, so is its constant multiple \(cg\). Taking \(c=\left(\int_{X_q}\dd V_g\right)^{-1/2}\), we have \(\int_{X_q}\dd V_{cg}=1\). \[\Gamma_{X_q}([g])=\int_{X_q}S^{\Ch}(cg)\dd V_{cg}=c\int_{X_q}S^{\Ch}(g)\dd V_{g}=4c\int_{X_q}a\dd V_g>0.\]
	\end{proof}
	
	\section{Properties of Candidate Solutions}
	\begin{lemma}
		\label{lm2}
		Let \(f\in C^\infty(X_q,\mathbb{R})\) be such that \(S^{\Ch}(\e^fg)\equiv \lambda\) for some \(\lambda\in \mathbb{R}\). Then \(\lambda>0\). Denote by \(\tilde{f}\) the lift of \(f\) to \(W\). Then on \(U=\{(z_0,z_1)\in \mathbb{C}^2\mid z_0z_1\neq 0\}\), \(\tilde{f}=F(t)\) for some smooth function \(F\), where \(t=\log|z_1|-3\log|z_0|\). Moreover, \(F\) is bounded and \(F'(-\infty)=F'(+\infty)=0\).
	\end{lemma}
	\begin{proof}
		On \(X_q\), \(\log\det (\e^fC)=2f+\log\det C\). By \eqref{csc} we obtain
		\begin{equation}
			\label{cul}
			S^{\Ch}(\e^fg)=-2\e^{-f}g^{\bar{l}k}\p k\pb{l}\left(2f+\log\det C\right)=\e^{-f}\left(\Delta^{\Ch}_gf+S^{\Ch}(g)\right).
		\end{equation}
		Substituting \eqref{la} into equation \eqref{cul}, we obtain the conformal equation
		\begin{equation}\label{con}
			-\Delta_gf+aZf=-\lambda \e^f+4a.
		\end{equation}
		Integrating \eqref{con} over \(X_q\), one obtains
		\begin{equation}
			\lambda\int_{X_q} \e^f\dd V_g=-\int_{X_q}aZf\dd V_g+4\int_{X_q}a\dd V_g.
		\end{equation}
		Because \(aZf=Z(af)-fZa=Z(af)\), we have \(\int_{X_q}aZf\dd V_g =0\). Hence
		\[\lambda=\frac{4\int_{X_q}a\dd V_g}{\int_{X_q} \e^f\dd V_g}>0.\]
		\begin{claim}\label{clm:key}
			\(Zf=0\) on \(X_q\).
		\end{claim}
		\begin{proof}[Proof of Claim~\ref{clm:key}]
			\renewcommand{\qedsymbol}{\(\lozenge\)}
			Multiplying \eqref{con} by \(Zf\) and integrating over \(X_q\), we obtain
			\begin{equation}
				\int_{X_q} a \left(Zf\right)^2\dd V_g=\int_{X_q} Zf\Delta_gf\dd V_g+4\int_{X_q} aZf\dd V_g-\lambda\int_{X_q} \e^fZf\dd V_g.
			\end{equation}
			
			We prove that the left-hand side vanishes by showing that each term of the right-hand side vanishes. For the first term, we have
			\[\begin{aligned}
				\int_{X_q}Zf\Delta_gf\dd V_g&=-\int_{X_q}Zf\Div_g(\nabla_gf)\dd V_g\\
				&=\int_{X_q}\langle\nabla_g(Zf),\nabla_g f \rangle_g\dd V_g\\
				&=\frac{1}{2}\int_{X_q}Z\langle\nabla_gf,\nabla_gf\rangle_g\dd V_g\\
				&=0.
			\end{aligned}\]
			We have already shown that the second term of the right-hand side vanishes. For the third term, \(\int_{X_q}\e^fZf\dd V_g=\int_{X_q} Z(\e^f)\dd V_g=0\). 
			
			Since \(a(Zf)^2\ge 0\) and \(a(Zf)^2\) is continuous, \(a(Zf)^2=0\) on \(X_q\). Because \(a\neq 0\) on a dense subset of \(X_q\), \(Zf=0\) on a dense subset of \(X_q\). Therefore \(Zf\equiv 0\) by the continuity of \(Zf\).
		\end{proof}
		
		Because \(Zf\equiv 0\), \((\Phi_\tau)^*(\tilde f)=\tilde f\) for each \(\tau\in\mathbb{R}\). Because \(\tilde{f}\) is the lift of \(f\), \(T^*\tilde f=\tilde f\). Hence \((T\circ \Phi_{-\log q})^*\tilde f=\tilde f\), i.e., \(\tilde f(z_0\e^{\i\alpha},z_1\e^{\i\beta})=\tilde f(z_0,z_1)\). Next, we show that \(\tilde f\) is independent of the arguments of \(z_0\) and \(z_1\). Fix \(|z_0|=\rho_0\) and \(|z_1|=\rho_1\). Then \(\tilde f\) can be viewed as a smooth function defined on \(S^1\times S^1\). Write \(\tilde f_{\rho_0,\rho_1}(w_0,w_1)=\tilde f(\rho_0w_0,\rho_1w_1)\) for \((w_0,w_1)\in S^1\times S^1\). 
		Then
		\begin{equation}\label{feq}
			\tilde f_{\rho_0,\rho_1}(\e^{\i\alpha}w_0,\e^{\i\beta}w_1)=\tilde f_{\rho_0,\rho_1}(w_0,w_1).
		\end{equation}
		By Fourier expansion, \(\tilde f_{\rho_0,\rho_1}\) can be written uniquely in the form \[\sum_{m,n\in\mathbb{Z}}c_{m,n}w_0^{m}w_1^{n},\]
		where the series converges absolutely and uniformly.
		Therefore we have
		\begin{equation}
			\sum_{m,n\in\mathbb{Z}}c_{m,n}w_0^{m}w_1^{n}=\sum_{m,n\in\mathbb{Z}}c_{m,n}\left(\e^{\i\alpha}w_0\right)^{m}\left(\e^{\i\beta}w_1\right)^{n}=\sum_{m,n\in\mathbb{Z}}c_{m,n}\e^{\i(m\alpha+n\beta)}w_0^{m}w_1^{n}.
		\end{equation}
		By the uniqueness of the Fourier expansion, we get \(c_{m,n}=c_{m,n}\e^{\i(m\alpha+n\beta)}\) for all \(m,n\in \mathbb{Z}\). If \(c_{m,n}\) is nonzero for some integers \(m\) and \(n\), then \(m\sqrt{2}+n\sqrt{3}\in\mathbb{Z}\). Hence \(m=n=0\). Consequently \(\tilde f_{\rho_0,\rho_1}\) is constant for each \(\rho_0,\rho_1>0\). Equivalently, \(\tilde f\) is independent of the arguments of \(z_0\) and \(z_1\). Then for \((z_0,z_1)\in U\), \(\tilde{f}(z_0,z_1)=\tilde f(|z_0|,|z_1|)=(\Phi_{-\log |z_0|})^*\tilde{f}(|z_0|,|z_1|)=\tilde{f}(1,|z_1|/|z_0|^3)\). Let \(F(t)=\tilde{f}(1,\e^t)\). Then \(\tilde{f}=F(t)\) on \(U\).
		
		Because of the compactness of \(X_q\), \(f\) and \(|\dd f|^2_g\) are bounded. Hence \(F(t)\) is bounded. Because the covering map \(\pi:W\to X_q\) preserves the Riemannian metric, \(|\dd\tilde f|^2_g\) is equal to \(\pi^{*}(|\dd f|^2_g)\), so it is bounded. In the coordinates \((t,r,\psi,\varphi)\), the Gram matrix is \(G=\mathrm{diag}(C,C)\), where \(C=\begin{pmatrix}
			\e^s+b^2&b\\b&1
		\end{pmatrix}.\) 
		Let \(g^{ij}\) be the \((i,j)\)-th entry of \(G^{-1}\). On \(U\), we have \(|\dd\tilde{f}|^2_g=g^{ij}\partial_i\tilde f\partial_j\tilde f\). Because \(\tilde{f}\) depends only on \(t\), \(\partial_r\tilde f=\partial _\psi\tilde f=\partial _\varphi\tilde f=0\). Therefore we get \[|\dd\tilde{f}|^2_g=g^{11}(\partial _t \tilde f)^2=\e^{-s}F'(t)^2=\e^{-2t}\left(1+\e^{2t}\right)^{4/3}F'(t)^2,\]
		which is bounded. This implies that \(F'(t)=O(\e^{-{t}/{3}})\) as \(t\to +\infty\) and \(F'(t)=O(\e^{t})\) as \(t\to -\infty\). In particular, \(F'(-\infty)=F'(+\infty)=0\).
		
	\end{proof}
	\section{Proof of the Main Theorem}
	\begin{proof}[Proof of Theorem~\ref{MT}.]
		Let \(f\in C^\infty(X_q,\mathbb{R})\) be such that \(S^{\Ch}(\e^fg)\equiv \lambda\) for some \(\lambda\in \mathbb{R}\). By Lemma~\ref{lm2}, \(\lambda>0\) and \(\tilde{f}=F(t)\). We have \(\Delta^{\Ch}_g(\tilde f)=-\e^{-s}F''(t)\). Substituting \(\Delta^{\Ch}_g(\tilde f)=-\e^{-s}F''(t)\) and \(S^{\Ch}(g)=-\frac12 \e^{-s}s''(t)\) into equation \eqref{cul}, we obtain
		\[-\lambda\e^{F+s}=F''+\frac12s''.\]
		Set \(u=F'+\frac12 s'\), \(v=\lambda\e^{F+s}\); then \(u\) and \(v\) satisfy the following system of ordinary differential equations:
		\begin{equation}
			\begin{aligned}
				-u'&=v>0,\\
				v'&=\left(u+\frac{1}{2}s'\right)v.
			\end{aligned}
		\end{equation}
		Since \(F\) is bounded and \(s(\pm\infty)=-\infty\), we obtain \(v(\pm\infty)=0\). Since \(F'(\pm\infty)=0\), \(s'(-\infty)=2\), \(s'(+\infty)=-2/3\), it follows that \(u(-\infty)=1\), \(u(+\infty)=-1/3\).
		
		Let \(E=\left(u-\frac13\right)^2+2v\); then \(E(\pm\infty)=\frac49\). On the other hand, \(E'=2\left(u-\frac13\right)u'+2v'=(s'+\frac23)v\), hence
		\[E'=\frac{8v}{3(1+\e^{2t})}>0.\]
		Since \(E'>0\), \(E\) is strictly increasing, which contradicts \(E(-\infty)=E(+\infty)\).
	\end{proof}
	
	\bibliographystyle{amsplain}
	\bibliography{citation}
\end{document}